\documentclass[11pt,reqno]{amsart}
\usepackage[T1]{fontenc}
\usepackage{cite}
\usepackage{lmodern,amsmath,amssymb,amsthm,mathrsfs,enumerate,xcolor,hyperref}
\usepackage[margin=27mm]{geometry}
\newtheorem{thm}{Theorem}[section]

\newtheorem{lem}[thm]{Lemma}

\newtheorem{prop}[thm]{Proposition}
\newtheorem{cor}[thm]{Corollary}

\theoremstyle{definition}\newtheorem{de}[thm]{Definition}
\theoremstyle{remark}\newtheorem{re}[thm]{Remark}
\newtheorem{rem}[thm]{Remark}
\numberwithin{equation}{section}
\newcommand{\Z}{\mathbb Z}\newcommand{\R}{\mathbb R}
\newcommand{\Be}{\mathrm{Be}}
\begin{document}
\title[Common spectra for product-form digit sets]{Common spectra with prescribed Beurling densities\\for product-form Hadamard digit sets}
\author{SHENG-JIAN LI$^{1}$,}
\author{TING ZHOU$^{2~\mathbf{*}}$}
\address{$^1$College of Teacher Education, Quzhou University, Quzhou, Zhejiang 324000, China; and $^2$School of Mathematicsand Statistics, Central South University, Changsha 410085, China}
\email{carlst@163.com\;(S.-J. Li)}
\email{tingzhouhn@163.com\;(T.Z)}
\keywords{Self-similar spectral measures; product-form Hadamard triples;
spectral eigenvalue sets; Beurling dimension;upper Beurling density.\\
$^{\mathbf{*}}$\,\,  Corresponding author}
\date{\today}
\begin{abstract}
Let $N\geq 2$ be an integer, and let $(N,D,L_1\oplus L_2)$
be a product-form Hadamard triple with $2\leq\#D<N$.
Let $\mu_{N,D}$ be the associated self-similar probability
measure and $\mathcal T$ the corresponding multiplier set.  In this paper, we prove that for all $0\leq\sigma\leq\log \# D/\log N$, the spectral eigen-subspace
\begin{align*}
V^{(\sigma)}(\mu_{N,D}, \mathcal{T})=\{\Lambda: t\Lambda\mbox{ is a spectrum of $\mu_{N,D}$ for all $t\in\mathcal{T}$ }\;\mbox{and}\;\dim_{\mathrm{Be}}\Lambda=\sigma\}
\end{align*}
has the cardinality of the continuum, where $\mathcal{T}$ is the multiplier set relevant to  $(N,D,L_1\oplus L_2)$.
Moreover, for every $0<\sigma<\log \# D/\log N$ and every $0\leq\zeta\leq\infty$, the spectral eigen-subspace
\begin{align*}
V^{(\sigma)}_\zeta(\mu_{N,D}, \mathcal{T})=\{\Lambda: t\Lambda\mbox{ is a spectrum of $\mu_{N,D}$ for all $t\in\mathcal{T}$, }\dim_{\mathrm{Be}} \Lambda = \sigma\;\mbox{and}\; D_\sigma^+(\Lambda)=\zeta\}
\end{align*}
also has the cardinality of the continuum.
We further prove that these results generalize to the higher stage product-form Hadamard triples.
\end{abstract}
\maketitle
\tableofcontents

\section{Introduction}
Let \(\mu\) be a Borel probability measure on \(\mathbb{R}^n\). We define \(\mu\) as a \textit{spectral measure} if a countable set \(\Lambda \subset \mathbb{R}^n\) (referred to as a \textit{spectrum} for \(\mu\)) exists such that the exponential functions \(E_\Lambda := \{e_\lambda(x) := e^{2\pi i \langle \lambda, x \rangle} : \lambda \in \Lambda\}\) constitute an orthogonal basis of \(L^2(\mu)\). If \(\mu\) is the Lebesgue measure restricted to a bounded Borel set \(\Omega \subset \mathbb{R}^n\), we call \(\Omega\) a \textit{spectral set}.

Spectral measures have a long and rich research history, largely motivated by Fuglede's influential 1974 conjecture \cite{Fu}. This conjecture posited an equivalence for bounded measurable sets \(\Omega \subset \mathbb{R}^n\):
\[
\Omega \text{ is spectral} \quad \mbox{if and only if}\quad \Omega \text{ tiles } \mathbb{R}^n \text{ by translation}
\]
(Here, tiling means there exists a set \(\mathcal{T} \subset \mathbb{R}^n\) such that \(\Omega \oplus \mathcal{T}\) covers \(\mathbb{R}^n\) up to a set of measure zero).
Tao \cite{Tao04}  initially showed that the conjecture fails in dimensions $n\geq5$.
Subsequent work extended counterexamples to all dimensions $n\geq3$ \cite{FR06,KM06,M05}.
Recently, Zhang \cite{Zhang26} showed that both directions of
the conjecture fail in dimension two, leaving only the
one-dimensional case open.
For further progress on this conjecture, see
\cite{Laba01,Laba23,LW96,LM22} and the references therein.

In the realm of singular continuous spectral measures, Jorgensen and Pedersen \cite{JP98} made a foundational breakthrough in 1998 by identifying the first singular, non-atomic spectral measure: the \(\frac{1}{4}\)-Cantor measure \(\mu_{4,\{0,2\}}\). They proved that the set
\[
\Lambda = \left\{ \sum_{j=0}^n 4^j a_j : a_j \in \{0, 1\}, n \ge 1 \right\}
\]
serves as a spectrum for \(\mu_{4,\{0,2\}}\). This pioneering research generated immense interest in Fourier analysis on fractals, inspiring a wide array of subsequent studies \cite{Dai16,Dai12,DC21,DHS09,HL08,JKS11,LW02,LMW22,LZWC21,LLZ23,LDL22}.

Let $N\geq2$ be an integer and let $D\subset\mathbb{Z}$ be a finite set.
A notable theorem of Hutchinson \cite{Hu} implies that there exists a unique self-similar measure such that for any Borel set $E$,
\begin{align}\label{1.1}
\mu_{N,D}(E)=\frac{1}{\# D}\sum_{d\in D}\mu_{N,D}(NE-d),
\end{align}
where $\# D$ is the cardinality of $D$. Equivalently, $\mu_{N,D}$ can be written as the infinite convolution:
\begin{align*}
\mu_{N,D}=\delta_{N^{-1}D}*\delta_{N^{-2}D}*\cdots*\cdots,
\end{align*}
where $\delta_E=\frac1{\# E}\sum_{e\in E}\delta_e$.  Hadamard triples are a useful tool for studying the spectrality of  fractal measures.

\begin{de}
Let \(N \ge 2\) be an integer and let \(D, L \subset \mathbb{Z}\) satisfy \(\#D = \#L = m\).
The triple \((N, D, L)\) is a \textit{Hadamard triple} if
\[
\frac{1}{\sqrt{m}} \left( e^{2\pi i d\ell/N} \right)_{d \in D, \ell \in L}
\]
is a unitary matrix.
\end{de}
{\L}aba and Wang \cite{LW02} prove that if  \((N, D, L)\) forms a Hadamard triple, then the associated self-similar
measure $\mu_{N,D}$ is a spectral measure. Dutkay, Haussermann, and Lai \cite{DHL19} extend this result to the self-affine measures in higher dimensions.  Although Hadamard triples provide a sufficient condition for generating spectral self-similar measures, this condition is not necessary (see Example 3.20 in \cite{DJ09} for a counterexample). This limitation motivates the search for weaker structural conditions. An and Lai \cite{AL23} introduced the product-form Hadamard triples to study a broader class of self-similar measures.
\begin{de}[\cite{AL23}]\label{de1.2}
Let \(N \ge 2\) be an integer, and let \(L_1,L_2\) be frequency sets with \(\#L_1=n\) and \(\#L_2=b\). We say that \((N,D,L_1\oplus L_2)\) is a \textit{product-form Hadamard triple} if there exist an integer \(r\geq1\) and sets \(A=\{a_0,\ldots,a_{n-1}\}\) and \(B_i\) such that
\begin{equation*}
D=\bigcup_{i=0}^{n-1}(\{a_i\}+N^rB_i),\quad \# B_i=b,
\end{equation*}
and
\begin{equation*}
 (N,A,L_1),\quad(N,B_i,L_2),\quad
 (N,A\oplus B_i,L_1\oplus L_2)
 \quad\text{are Hadamard triples for every }i.
\end{equation*}
\end{de}

An and Lai further introduced the following higher-stage product-form Hadamard triple.

\begin{de}[\cite{AL23}]\label{de1.3}
We say that \((N, D, L_0 \oplus \dots \oplus L_k)\) is a \((k\)-stage) \textit{product-form Hadamard triple} if there exist positive integers \(\ell_1, \dots, \ell_k\) such that \(D=D^{(k)}\) 	is generated by the following procedure:
\begin{equation*}
\begin{cases}
D^{(0)} = \mathcal{E}_0 \\
D^{(1)} = \bigcup_{d_0 \in D^{(0)}} (d_0 + N^{\ell_1} \mathcal{E}_1(d_0)) \\
D^{(2)} = \bigcup_{d_1 \in D^{(1)}} (d_1 + N^{\ell_1+\ell_2} \mathcal{E}_2(d_1)) \\
\quad \vdots \\
D^{(k)} = \bigcup_{d_{k-1} \in D^{(k-1)}} (d_{k-1} + N^{\ell_1+\dots+\ell_k} \mathcal{E}_k(d_{k-1})) ,
\end{cases}
\end{equation*}

\vspace{1em}

and we have the following conditions for \(\mathcal{E}_j(d_{j-1})\) and \(L_j\):

\begin{enumerate}
    \item[(i)] \((N, \mathcal{E}_0, L_0)\) and \((N, \mathcal{E}_j(d), L_j)\) are Hadamard triples for all \(d \in D^{(j-1)}, j = 1, \dots, k\).
    \item[(ii)] For all \(1 \le m \le k\),
\end{enumerate}

\[
(N, \mathcal{E}_0 \oplus \mathcal{E}_1(d_0) \oplus \dots \oplus \mathcal{E}_m(d_{m-1}), {L}_0 \oplus {L}_1 \oplus \dots \oplus {L}_m)
\]

and

\[
(N, \mathcal{E}_m(d_{m-1}) \oplus \mathcal{E}_{m+1}(d_m) \oplus \dots \oplus \mathcal{E}_k(d_{k-1}), {L}_m \oplus {L}_{m+1} \oplus \dots \oplus {L}_k)
\]

are Hadamard triples for all \(d_j \in{D}^{(j)}\) with \(j = 0, \dots, k-1\).
\end{de}

An and Lai \cite{AL23} proved that every self-similar measure generated by a product-form Hadamard
triple is a spectral measure.  In particular, their work provides a unified framework to demonstrate the spectrality of self-similar tiles whose digit sets fail the ordinary Hadamard triple condition.

The spectral eigenvalue problem has attracted considerable attention owing to its close connection with the convergence of Fourier expansions (see \cite{S00,DHS14,PA23,S06}). We state the problem as follows:

\textit{For a singular spectral measure $\mu$, given a spectrum $\Lambda$ of $\mu$, find all values $t\in\mathbb{R}$ such that $t\Lambda$ is also a spectrum of $\mu$.}

A set \(\mathcal{A} \subset \mathbb{R}\) is termed a spectral eigenvalue set of \(\mu\) if there exists a common spectrum \(\Lambda\) such that \(a\Lambda\) is a spectrum of \(\mu\) for every \(a \in \mathcal{A}\).
The collection of all eigenvalue-spectra (considered equivalent
under translation)  is called the \textit{spectral eigen-subspace:}
\begin{align*}
V(\mu,\mathcal{A})=\{\Lambda:a\Lambda\;\mbox{is a spectrum of } \mu\;\mbox{for every }a\in\mathcal{A}\}.
\end{align*}
Deng, Fu, and Kang \cite{DFK24} demonstrated that, for the middle-fourth Cantor measure \(\mu_{4,\{0,2\}}\), the set of odd integers constitutes a spectral eigenvalue set, and that the associated spectral eigen-subspace possesses the cardinality of the continuum. Within the framework of the classical Hadamard triple condition, Kong, Li, and Wang \cite{KLW26} showed that if a set \(\mathcal{A} \subset \{p \in \mathbb{Z}: \gcd(p,q) = 1\}\) is generated by only finitely many prime factors, then \(\mathcal{A}\) serves as a spectral eigenvalue set for \(\mu_{q,D}\), yielding an infinite \(V(\mu_{q,D}, \mathcal{A})\). They further questioned if \(V(\mu_{q,D}, \mathcal{A})\) always has the cardinality of the continuum. Recently, Lu \cite{Lu,LuDensity} provided an affirmative answer by eliminating the finite prime factor restriction and demonstrating that the corresponding spectral eigen-subspaces have the cardinality of the continuum. In particular, Lu obtained the following more general result in terms of the Beurling dimension and Beurling density.

Let \(E\subset\mathbb{R}\) be a discrete set and let \(v>0\). 	For $h>0$, define
\begin{equation}\label{1.4}
M_E(h)=\sup_{x\in\mathbb{R}}\#\bigl(E\cap(x-h,x+h)\bigr),
\qquad
D_v^+(E)=\limsup_{h\to\infty}\frac{M_E(h)}{h^v}.
\end{equation}
We call $D_v^+(E)$  the upper $v$-Beurling density of $E$, and define the Beurling dimension of \(E\) by
\begin{align}\label{1.5}
\dim_{\mathrm{Be}}E=\inf\{v>0:D_v^+(E)=0\}.
\end{align}

\begin{thm}[\cite{LuDensity}]\label{Lu}
Let $(N,D,L)$ be a Hadamard triple on $\mathbb R$
with $2\leq\#D<N$. Let
\begin{equation*}
\mathcal T_0=\left\{t\in\Z\setminus\{0\}:
\begin{array}{l}
(N,D,tL)\;\mbox{is a Hadamard triple}
\end{array}\right\}
\end{equation*}
be the multiplier set relevant to  \((N,D,L)\). Then for all $0<\sigma<\log \#D/\log N$ and all $\zeta\in[0,+\infty]$,
\begin{align*}
V_\zeta^{(\sigma)}(\mu_{N,D}, \mathcal{T}_0)= \{\Lambda \in V(\mu_{N,D}, \mathcal{T}_0) : \dim_{\mathrm{Be}} \Lambda=\sigma\quad\mbox{and}\quad D_\sigma^+(\Lambda)=\zeta\}
\end{align*}
has the cardinality of the continuum.
\end{thm}

Inspired by Lu, we consider the spectral eigenvalue problem for the self-similar measure $\mu_{N,D}$ associated with the product-form Hadamard triple $(N,D,L_1\oplus L_2)$, and obtain the following result. While Yang and Wang \cite{YW} also studied this problem and established the first assertion in a recent work, our approach is different from theirs. More importantly, we establish a finer result (the second assertion) concerning the prescribed upper Beurling density.

\begin{thm}\label{thm1.1}
Let $(N,D,L_1\oplus L_2)$ be a product-form Hadamard triple with $2\leq\# D<N$. Let $\mu_{N,D}$ be defined by \eqref{1.1}.   For every $\sigma\in[0,\log \# D/\log N]$, the spectral eigen-subspace
\begin{align*}
V^{(\sigma)}(\mu_{N,D}, \mathcal{T})= \{\Lambda \in V(\mu_{N,D}, \mathcal{T}) : \dim_{\mathrm{Be}} \Lambda=\sigma\}
\end{align*}
has the cardinality of the continuum, where $\mathcal T$ is the multiplier set relevant to  $(N,D,L_1\oplus L_2)$, defined by
\begin{align}\label{1.7}
\mathcal T=\left\{t\in\Z\setminus\{0\}:
\begin{array}{l}
(N,D,t(L_1\oplus L_2))\;\mbox{is a product-form Hadamard triple}
\end{array}\right\}.
\end{align}
 Furthermore, for $0<\sigma<\log \# D/\log N$ and any $\zeta\in[0,+\infty]$,
\begin{align*}
V^{(\sigma)}_\zeta(\mu_{N,D}, \mathcal{T}) = \{\Lambda \in V(\mu_{N,D}, \mathcal{T}) : \dim_{\mathrm{Be}} \Lambda = \sigma\quad \mbox{and}\quad D_\sigma^+(\Lambda)=\zeta\}
\end{align*}
has the cardinality of the continuum.
\end{thm}

This result can be generalized to the higher-stage product-form Hadamard triple defined in Definition \ref{de1.3}.
\begin{cor}\label{cor1.3}
Suppose that $2\leq\# D<N$ and $(N,D,L_0\oplus\cdots\oplus L_{k})$ is a $k$-stage product-form Hadamard triple. Define
\begin{align*}
\mathcal{T}_*=\{t\in\mathbb{Z}\setminus\{0\}:(N,D,t(L_0\oplus\cdots\oplus L_{k}))\;\mbox{is a $k$-stage product-form Hadamard triple}\}.
\end{align*}
Then the assertions in Theorem \ref{thm1.1}, with $\mathcal{T}$ replaced by $\mathcal{T}_*$, also hold.
\end{cor}
This paper is organized as follows. In Section \ref{Section2}, we present some preparatory materials.
In Section \ref{Section3}, we construct common spectra for the multiplier set $\mathcal{T}$ by recursively building frequency sets \(\Lambda_*(I)\) indexed by binary encodings \(I\in\{1,2\}^{\mathbb N}\).
In Section \ref{Section4}, we develop a density-calibration counting argument to construct digit sets with prescribed Beurling dimension and upper Beurling density, which is key to  proving Theorem \ref{thm1.1}.
In the last section, we give the proofs of Theorem \ref{thm1.1} and Corollary \ref{cor1.3}.

\section{Preliminaries}\label{Section2}
Given a Borel probability measure $\nu$ on $\mathbb{R}$, the Fourier transform of $\nu$ is defined as
\begin{align*}
\hat\nu(\xi)=\int e^{-2\pi ix\xi}d\nu(x),\quad \xi\in\mathbb{R}.
\end{align*}

For a finite set $E$, write
\begin{align*}
m_E(\xi)=\frac1{\# E}\sum_{e\in E}e^{-2\pi ie\xi},\quad \xi\in\mathbb{R}.
\end{align*}
The following equivalent results of Hadamard triples relate the finite Fourier matrix to the spectra of the partial convolutions.

\begin{lem}[\cite{LW02}]\label{lem2.0}
Let $q\geq2$ and $\mathcal{D}, \mathcal{L} \subset \mathbb{Z}$ with $\# \mathcal{D} = \#\mathcal{L}$. The following are equivalent.
\begin{itemize}
    \item[(i)] \textit{\((q,  \mathcal{D}, \mathcal{L})\) is a Hadamard triple;}
    \item[(ii)] \textit{the elements of \(\mathcal{L}\) are distinct modulo \(q\), and replacing them by their residues gives a Hadamard triple;}
    \item[(iii)] \textit{\(\sum_{\ell \in\mathcal{L}} |m_\mathcal{D}((\xi + \ell)/q)|^2 = 1\) for all \(\xi \in \mathbb{R}\).}
\end{itemize}
\end{lem}

Let \((N,D,t(L_1\oplus L_2))\) be a product-form
Hadamard triple as in Definition \ref{de1.2}.
An and Lai \cite{AL23} give the following result.
\begin{thm}[\cite{AL23}]\label{thm2.1}
Under the hypotheses and with the notation of
Theorem \ref{thm1.1}, write
\begin{equation*}
\mathcal{D}=D+ND+N^2D+\cdots+N^{r-1}D.
\end{equation*}

For $\mathbf{i}=i_0,\dots,i_{r-1}$ with $0\leq i_j\leq n-1$, denote
\[
\mathcal{A}=\bigoplus_{j=0}^{r-1}N^jA
,\quad \mathcal{B}_{\mathbf{i}}
=
\bigoplus_{j=0}^{r-1} N^j B_{i_j},
\]
and
\[
\mathcal{L}_{1}:=\bigoplus_{j=0}^{r-1}N^jL_1,
\qquad
\mathcal{L}_{2}:=\bigoplus_{j=0}^{r-1}N^jL_2.
\]
Then
\begin{align*}
(N^r,\mathcal{A},\mathcal{L}_{1}),\quad
(N^r,\mathcal{B}_{\mathbf{i}},\mathcal{L}_{2}),\quad (N^r,\mathcal{A}\oplus \mathcal{B}_{\mathbf{i}},\mathcal{L}_{1}\oplus \mathcal{L}_{2})
\end{align*}
are Hadamard triples for all $\mathbf{i}$, and
\begin{align}\label{2.1}
\mu_{N,D}=\mu_{N^r,\mathcal{D}}:=\mu_{q,\mathcal{D}}.
\end{align}
\end{thm}

Let $\mu=\mu_{q,\mathcal{D}}$ be defined  by \eqref{2.1}. Then
\begin{align*}
\hat\mu(\xi)=\prod_{k=1}^{\infty}m_{\mathcal{D}}(q^{-k}\xi),\quad \xi\in\mathbb{R}.
\end{align*}
With the same notation as in Theorem \ref{thm2.1}, set
\begin{equation}\label{(2.1)}
 W(x)=\frac1{n^r}\sum_{\mathbf{
i}\in\{0,\cdots,n-1\}^r}|m_{\mathcal{B}_{\mathbf{i}}}(x)|^2,\quad
 W_t(x)=W(tx),\quad \hat\nu_t(x)=\widehat\mu(tx),\quad
 F=q^{-1}\mathcal{L}_2.
\end{equation}
Choose the representatives of $\mathcal{L}_2$ in $\{0,\ldots,q-1\}$ and translate
$\mathcal{L}_2$ so that $0\in \mathcal{L}_2$; translations preserve every Hadamard condition.
Then $F\subset[0,1)$ and $F\cap\Z=\{0\}$.
We may rotate $\mathcal{L}_1\oplus \mathcal{L}_2$ modulo $q$ to a set $\mathcal{L}$ such that
\begin{equation}\label{(2.2)}
 0\in \mathcal{L}\subset\{0,\ldots,q-2\},\qquad\# \mathcal{L}=(\# D)^r.
\end{equation}
In the following, we give a weighted identity for translates of $\mathcal{L}$ and its consequences for the partial convolutions.
\begin{lem}\label{lem2.1}
Let $\mathcal T$ be defined by \eqref{1.7}. For every $t\in\mathcal T$ and every translate $K=\mathcal{L}+u$ modulo $q$, represented in $\{0,\ldots,q-1\}$,
\begin{equation}\label{(2.3)}
 \sum_{l\in K}\left|m_{\mathcal{D}}\left(\frac{t(x+l)}q\right)\right|^2
                  W_t\left(\frac{x+l}q\right)=W_t(x).
\end{equation}
Moreover,
\begin{equation}\label{(2.4)}
 \sum_{f\in F}W(x+tf)=1
 \quad \mbox{and}\quad|\hat\nu_t(x)|^2\leq W_t(x).
\end{equation}
\end{lem}
\begin{proof}
By Theorem \ref{thm2.1} and row orthogonality, we have
\begin{align*}
\mathcal T=\left\{t\in\Z\setminus\{0\}:
\begin{array}{l}
(q,\mathcal{A},t\mathcal{L}_1),\ (q,\mathcal{B}_{\mathbf{i}},t\mathcal{L}_2),\text{ and }
(q,\mathcal{A}\oplus\mathcal{B}_{\mathbf{i}},t(\mathcal{L}_1\oplus \mathcal{L}_2))
\\\text{are Hadamard triples for all }
\mathbf{i}\in\{0,\ldots,n-1\}^r.
\end{array}\right\}.
\end{align*}
For $\mathbf{i}=(i_0,\ldots,i_{r-1})$, write
$a_{\mathbf{i}}=\sum_{j=0}^{r-1}N^ja_{i_j}$. Since $t,l$ are integers, it follows that
\begin{align}\label{2.5}
 m_{\mathcal{D}}\left(\frac{t(x+l)}q\right)
   =\frac1{n^r}\sum_{\mathbf{
   i}\in\{0,\cdots,n-1\}^r} e^{-2\pi i ta_{\mathbf{i}}(x+l)/q}m_{\mathcal{B}_{\mathbf{i}}}(tx).
\end{align}
By Lemma \ref{lem2.0} (ii), for all $a,a'\in\mathcal{A}$ and $v,v'\in \mathcal{B}_{\mathbf{j}}$, we have
\[
\sum_{l\in K}
e^{-2\pi it[(a+v)-(a'+v')]l/q}
=
\begin{cases}
0,&(a,v)\neq(a',v'),\\
\#\mathcal D,&(a,v)=(a',v').
\end{cases}
\]
This and \eqref{2.5} show	 that the left-hand side of \eqref{(2.3)} equals $\frac1{n^r}\sum_{\mathbf{
i}\in\{0,\cdots,n-1\}^r}|m_{\mathcal{B}_{\mathbf{i}}}(tx)|^2$. Hence \eqref{(2.3)} holds. Lemma \ref{lem2.0} (iii) gives
$\sum_{f\in F}|m_{\mathcal{B}_{\mathbf{i}}}(x+tf)|^2=1$, from which the first result in \eqref{(2.4)} follows.
Applying the Cauchy-Schwarz inequality to \eqref{2.5}, we obtain $|m_{\mathcal{D}}(tx/q)|^2\leq W_t(x)$. Hence
\begin{align*}
|\hat\nu_t(x)|^2=|\hat\nu_t(x/q)|^2|m_{\mathcal{D}}(tx/q)|^2\leq W_t(x).
\end{align*}
The proof is complete.
\end{proof}

With the help of this result, we will establish several lemmas relating $\hat{\nu}_t$ and $W_t$ for all $t\in\mathcal T$.

\begin{lem}\label{thm3.1}
If $W_t(x)>0$, there is an integer $k$ such that $\hat\nu_t(x+k)\ne0$.
\end{lem}
\begin{proof}
Suppose, by the periodicity of $W_t$, that there exists $x_0\in[0,1)$ such that $W_t(x_0)>0$ and $\hat\nu_t(x_0+k)=0$ for all $k\in\mathbb{Z}$. We call any point satisfying the same two conditions as $x_0$ a periodic zero of $\hat\nu_t$. For every $x$ satisfying $W_t(x)>0$,  write
\begin{align*}
\Omega(x)=\left\{l:|m_{\mathcal{D}}(t(x+l)/q)|^2W_t((x+l)/q)>0\right\}\cap\{0,\ldots,q-1\}.
\end{align*}
Clearly, $\# \Omega(x)\geq2$. Otherwise, there exists some translate $K$ such that $\Omega(x)\cap K=\emptyset$ because of $\#\mathcal{D}<q$. Combining this with \eqref{(2.3)}, we obtain $W_t(x)=0$, a contradiction.

Now we claim that if $x$ is a periodic zero of
$\hat\nu_t$, then every point in
$q^{-1}(\{x\}+\Omega(x))$ is also a periodic zero
of $\hat\nu_t$.
Denote $y=(x+l)/q$, where $l\in\Omega(x)$.  Then $W_t(y)>0$, $|m_{\mathcal{D}}(ty)|>0$ and
\[
 0=\hat\nu_t(x+l+qk)=m_{\mathcal{D}}(ty)\hat\nu_t(y+k),\quad \forall\;k\in\mathbb{Z}.
\]
Thus the claim follows. Define $\Delta_0=\{x_0\}$ and
\begin{align*}
\Delta_n=\bigcup_{x\in\Delta_{n-1}}q^{-1}(\{x\}+\Omega(x)).
\end{align*}
Since $x_0$ is a periodic zero of $\hat\nu_t$,
it follows by induction that $\Delta_n$ consists
of periodic zeros of $\hat\nu_t$ for all $n\geq1$.

From $\# \Omega(x)\geq2$ and $\Delta_n\subset[0,1]$, we know that $\hat\nu_t$ has infinitely many zeros in $[0,1]$.
The Identity Theorem for Holomorphic Functions yields that $\hat\nu_t(\xi)=0$ on $\mathbb{R}$. This is impossible, thereby completing the proof.
\end{proof}

Having excluded periodic zeros of $\hat\nu_t$ on the set where $W_t>0$, we now strengthen this nonvanishing into a uniform weighted lower bound locally around every point of $[0,1]$.

\begin{lem}\label{thm3.2}
Let $\mathcal T$ be defined by \eqref{1.7}.
For every $t\in\mathcal{T}$, there exist $c_t,\delta_t>0$ and a bounded integer-valued function
$\kappa_t:[0,1]\to\Z$ such that
\begin{equation}\label{(3.1)}
 |\hat\nu_t(x+y+\kappa_t(x))|^2\geq c_tW_t(x+y)
 \quad(x\in[0,1],\ |y|<\delta_t).
\end{equation}
\end{lem}
\begin{proof}
Let $K$ be given in Lemma \ref{lem2.1}. When $W_t(x)>0$, define
\[
 R_l(x)=\frac{|m_{\mathcal{D}}(t(x+l)/q)|^2}{W_t(x)}.
\]
Applying the Cauchy-Schwarz inequality to \eqref{2.5}, we obtain $0\leq R_l\leq1$.
Indeed, each $R_l$ admits a real-analytic extension across the real zeros of $W_t$.
To see this, let $x_0$ be such a zero, and let $s$ denote the minimum order of vanishing at $x_0$ among the functions
\(m_{\mathcal B_{\mathbf i}}(tx)\). It can be seen from \eqref{2.5} that $m_{\mathcal{D}}(t(x+l)/q)$ vanishes to order at least $s$ at $x_0$. Thus $R_l$ has a removable singularity at $x_0$, and $0\leq R_l(x_0)\leq1$.

Dividing \eqref{(2.3)} with $K=\mathcal{L}$ by $W_t(x)$ yields
\begin{equation*}
 \sum_{l\in \mathcal{L}}R_l(x)W_t((x+l)/q)=1,\quad x\in\mathbb{R}.
\end{equation*}
From the uniform continuity of $R_l$ and $W_t$
and the finiteness of $\mathcal L$, there exists
$\delta>0$ such that for every $x\in[0,1]$,
there exists $l_x\in\mathcal L$ satisfying
\[
 R_{l_x}(x+y)\geq\frac1{2\#\mathcal{D}},\qquad
 W_t((x+y+l_x)/q)\geq\frac1{2\#\mathcal{D}}\quad(|y|<\delta).
\]
Put $K_t=\{v\in[0,1]:W_t(v)\geq1/(2\#\mathcal{D})\}$.
By Lemma \ref{thm3.1}, for every $v\in K_t$, there exists $k_v\in\Z$
such that $\hat\nu_t(v+k_v)\ne0$. Since $\hat\nu_t$ is continuous and $K_t$ is compact,
we can choose the integers $k_v$ and constants
$a_t,\varepsilon_t>0$ such that
\[
 |\hat\nu_t(v+z+k_v)|^2\geq a_t
 \quad(v\in K_t,\ |z|<\varepsilon_t),
\]
and $\{k_v:v\in K_t\}$ is bounded. Denote $v=(x+l_x)/q$
and $\kappa_t(x)=l_x+qk_v$. Hence
\begin{align*}
 |\hat\nu_t(x+y+\kappa_t(x))|^2
 &=|m_{\mathcal{D}}(t(x+y+l_x)/q)|^2
       |\hat\nu_t((x+y+l_x)/q+k_v)|^2\\
 &=R_{l_x}(x+y)|\hat\nu_t(v+y/q+k_v)|^2W_t(x+y)\\
 &\geq\frac{a_t}{2\#\mathcal{D}}W_t(x+y)
\end{align*}
for $|y|<\min(\delta,q\varepsilon_t)$. The proof is complete.
\end{proof}

With the uniform local lower bound \eqref{(3.1)} at hand, we next show that one may add arbitrarily large integer carries while preserving a comparable weighted lower bound.

\begin{lem}\label{thm3.3}
For each $t\in\mathcal T$, there exists an integer $b_t\geq1$ such that $\hat\nu_t(b_t)\ne0$.
Moreover, there is $\theta_t>0$ such that, uniformly for $x\in[0,1]$ and
$|y|\leq\delta_t/2$, all sufficiently large integers $R$ satisfy
\begin{equation*}
 |\hat\nu_t(x+y+\kappa_t(x)+q^Rb_t)|^2\geq\theta_tW_t(x+y).
\end{equation*}
\end{lem}
\begin{proof}
We first prove $\dim_{\mathcal H}$ (supp $\mu)\leq\log\# \mathcal{D}/\log q$, where $\dim_{\mathcal H} E$ is the Hausdorff dimension of the set $E$. For large $h$, since
\begin{align*}
\mathrm{supp}\;\mu=\left\{\sum_{k=1}^{\infty}q^{-k}d_k:d_k\in \mathcal{D}\right\},
\end{align*}
it follows that $\mathrm{supp}\;\mu$ can be covered by at most $(\#\mathcal{D})^h$ sets of
radius $Cq^{-h}<1$, where $C=\max\{|x|:x\in \mathcal{D}\}$.
From \cite{F}, we have $\dim_{\mathcal H}\mathrm{supp}\;\mu\leq\log \#\mathcal{D}/\log q$.

Let $\nu$ be the $\mathrm{mod}\;1$ measure of $\nu_t$, that is, $\nu=\nu_t\circ\pi^{-1}$, where $\pi(x)=x-\lfloor x \rfloor$. Suppose that $\hat{\nu}_t(k)=0$ for all integers $k\geq1$. A simple calculation gives $\hat{\nu}(k)=0$ for all non-zero integers $k$. From uniqueness of Fourier coefficients, $\nu$ is the Lebesgue measure $\mathcal L^1|_{[0,1]}$ and $\mathrm{supp}\;\nu=[0,1]$. Note that \(\pi\) is a piecewise translation and \(\nu_t\) is compactly supported. Hence
\begin{align*}
1=\dim_{\mathcal H}(\mathrm{supp}\;\nu)\leq\dim_{\mathcal H}(\mathrm{supp}\;\nu_t)=\dim_{\mathcal H}(\mathrm{supp}\;\mu)\leq\frac{\log \#\mathcal{D}}{\log q}.
\end{align*}
This contradiction implies that there exists some integer $b_t\geq1$ satisfying  $\hat\nu_t(b_t)\ne0$.

From the continuity of $\hat{\nu}_t$, we can choose $a_t,\varepsilon_t>0$ such that
$|\hat\nu_t(b_t+v)|^2\geq a_t$ for $|v|<\varepsilon_t$.
By Lemma \ref{thm3.2}, we know that $x+y+\kappa_t(x)$ is bounded on the region $x\in[0,1]$ and $|y|<\delta_t$.
Hence
\begin{align*}
 |\hat\nu_t(x+y+\kappa_t(x)+q^Rb_t)|^2
 &=|\widehat\mu_R(t(x+y+\kappa_t(x) ))|^2|\hat\nu_t(q^{-R}(x+y+\kappa_t(x))+b_t)|^2\\
 &\geq a_t|\hat\nu_t(x+y+\kappa_t(x))|^2
\end{align*}
for sufficiently large $R$, where $\mu_R=*_{j=1}^R\delta_{q^{-j}\mathcal{D}}$. Combining the above inequality with \eqref{(3.1)}, we complete the proof by taking $\theta_t=a_tc_t$.
\end{proof}

\section{Constructing the common spectra}\label{Section3}
In this section, our main goal is to construct common spectra for $\mathcal{T}$ appearing in \eqref{1.7}. To this end, we use the following notation.

Let $\mathcal{L}$ be as in \eqref{(2.2)} and set
$d=\#\mathcal{D}$. Write
\[
\mathcal{L}=\{0=l_0<l_1<\cdots<l_{d-1}\}
\quad\text{and}\quad
\Omega=\{0,\ldots,d-1\}.
\]
For a word $U=u_1\cdots u_n\in\Omega^n$, define
\[
T_n(U)=\sum_{j=1}^n l_{u_j}q^{j-1}
\quad\text{and}\quad T_0(\emptyset)=0.
\]

Let $\{m_k\}_{k\geq0}$ be a strictly increasing sequence
of integers with $m_0=0$. Set $\Lambda_0=\{0\}$ and
define $\{\Lambda_k\}_{k\geq1}$ recursively as follows.
For each $k\geq1$, fix an integer-valued function
\[
c_k:\Lambda_{k-1}\times\Omega^{m_k-m_{k-1}}\to\Z
\]
satisfying
\[
c_k(\lambda,0^{m_k-m_{k-1}})=0,
\qquad \lambda\in\Lambda_{k-1}.
\]
Define
\[
\Lambda_k=\left\{
\lambda+q^{m_{k-1}}T_{m_k-m_{k-1}}(V)
+q^{m_k}c_k(\lambda,V):
\lambda\in\Lambda_{k-1},\;
V\in\Omega^{m_k-m_{k-1}}
\right\}.
\]
Clearly, $\Lambda_{k-1}\subset\Lambda_k$ for every
$k\geq1$.

\begin{prop}\label{thm4.1}
Let $W_t$ be defined by \eqref{(2.1)}. With the above notation, for every $t\in\mathcal T$,
\begin{equation}\label{(4.2)}
 \sum_{\lambda\in\Lambda_k}|\widehat\mu_{m_k}(t(\xi+\lambda))|^2
          W_t(q^{-m_k}(\xi+\lambda))=W_t(\xi),
\end{equation}
where $\mu_n=\ast_{k=1}^n\delta_{q^{-k}\mathcal{D}}$. Let $\Lambda_*=\bigcup_{k=1}^\infty\Lambda_k$. Then
\begin{equation}\label{(4.3)}
 S_t(\xi):=\sum_{\lambda\in\Lambda_*}|\hat\nu_t(\xi+\lambda)|^2\leq W_t(\xi).
\end{equation}
Furthermore, if there exists $\epsilon_t>0$ such that
for infinitely many $k\geq1$,
\begin{equation}\label{(4.4)}
 |\hat\nu_t(q^{-m_k}(\xi+\lambda))|^2
 \geq\epsilon_t W_t(q^{-m_k}(\xi+\lambda))
 \quad\forall\;|\xi|\leq1,\;\lambda\in\Lambda_k,
\end{equation}
then $S_t=W_t$ on \	 $\R$.
\end{prop}
\begin{proof}

From the  periodicity of $\hat\mu_k$ and $W_t$, iterating \eqref{(2.3)} $m_1$ times yields
\begin{align*}
W_t(\xi)=\sum_{\lambda\in\Lambda_1}|\hat\mu_{m_1}(t(\xi+\lambda))|^2W_t(q^{-m_1}(\xi+\lambda)).
\end{align*}
Similarly, applying \eqref{(2.3)} to $W_t(q^{-m_1}(\xi+\lambda))$ another $m_2-m_1$ times, we obtain
\begin{align*}
W_t(\xi)=\sum_{\lambda\in\Lambda_2}|\hat\mu_{m_2}(t(\xi+\lambda))|^2W_t(q^{-m_2}(\xi+\lambda)).
\end{align*}
Continuing this procedure gives \eqref{(4.2)}.

For any $k\geq1$ and $\lambda\in\Lambda_k$, it can be seen from \eqref{(2.4)} that
\begin{align*}
|\hat\nu_t(\xi+\lambda)|^2 \le |\widehat\mu_{m_k}(t(\xi+\lambda))|^2 W_t(q^{-m_k}(\xi+\lambda)).
\end{align*}
Summing over $\lambda\in\Lambda_k$ and comparing with \eqref{(4.2)},  we obtain
\begin{align*}
\sum_{\lambda\in\Lambda_k}|\hat\nu_t(\xi+\lambda)|^2
\leq W_t(\xi).
\end{align*}
Note that $\Lambda_k$ is increasing. Hence \eqref{(4.3)} follows from the monotone convergence theorem.

It is straightforward to verify that both $S_t$ and $W_t$ are real-analytic on $\mathbb{R}$.
We omit the details.
By \eqref{(4.3)} and the identity theorem, it suffices to prove that $S_t(\xi)\geq W_t(\xi)$ on $[0,1]$.
For $i\geq1$, denote $S_{t,i}(\xi)=\sum_{\lambda\in\Lambda_i}|\hat\nu_t(\xi+\lambda)|^2$.
Assume that $k>i$ satisfies \eqref{(4.4)}.  It follows from $\Lambda_k\subset\Lambda_*$  and \eqref{(4.2)} that for $|\xi|\leq1$,
\begin{align*}
S_t(\xi)&\geq S_{t,i}(\xi)+\sum_{\lambda\in\Lambda_k\setminus\Lambda_i}|\widehat\mu_{m_k}(t(\xi+\lambda))|^2
|\hat\nu_t(q^{-m_k}(\xi+\lambda))|^2\nonumber\\
&\geq  S_{t,i}(\xi)+\epsilon_t\left(W_t(\xi)-
 \sum_{\lambda\in\Lambda_i}|\widehat\mu_{m_k}(t(\xi+\lambda))|^2
 W_t(q^{-m_k}(\xi+\lambda))\right).
\end{align*}
Letting $k\rightarrow\infty$,  we obtain that the last sum converges to $S_{t,i}(\xi)$.
Hence $S_t(\xi)\geq S_{t,i}(\xi)+\epsilon_t(W_t(\xi)-S_{t,i}(\xi))$. As $i\to\infty$, we obtain $S_t(\xi)\geq W_t(\xi)$ on $[0,1]$. The proof is complete.
\end{proof}

Proposition \ref{thm4.1} shows that completeness follows once a uniform lower bound holds along infinitely many levels. We now introduce the combinatorial framework needed to construct frequencies with this property.

\begin{de}\label{de5.1}
A family
$\mathcal J_n\subset\Omega^n$  is called a prefix-closed increasing word sequence if
\[
 0^n\in\mathcal J_n,\quad\mathcal J_n0\subset\mathcal J_{n+1},\quad
 (\Omega^n\setminus\mathcal J_n)0\subset\Omega^{n+1}\setminus\mathcal J_{n+1},
 \quad\mathcal J_{n+1}\subset\mathcal J_n\Omega.
\]
Set $\mathcal J_0=\{\emptyset\}$ and $\Lambda(\mathcal J)=\bigcup_nT_n(\mathcal J_n)$.
\end{de}

Choose a sequence $\{t_k\}$ in $\mathcal T$ such that
\begin{align}\label{6.0}
    \#\{k\geq1:t_k=t\}=\infty,
    \qquad \forall\, t\in\mathcal T.
\end{align}
We shall choose two sequences
$\{m_k\}$ and $\{\gamma_k\}$ and construct
a frequency $\lambda_k(U,I)$ for
$U=u_1\cdots u_{m_k}\in\Omega^{m_k}$ and a finite binary
encoding $I=i_1\cdots i_k\in\{1,2\}^k$.

Let $\nu_t$ be defined by \eqref{(2.1)}.
For each $t\in\mathcal T$,  choose $\delta_t>0$
as in Lemma~\ref{thm3.3} such that
\begin{align*}
    |\widehat{\nu}_t(\xi)|^2\geq\frac12
    \qquad\text{whenever }|\xi|<\delta_t.
\end{align*}

Set $m_0=0$, $C_0=0$ and
$\lambda_0(\emptyset,\emptyset)=0$.
Suppose that the construction has been completed up to
stage $k-1$. For $k\geq2$, write
\begin{align*}
    C_{k-1}
    =\max\left\{
    \lambda_{k-1}(U,I):
    U\in\Omega^{m_{k-1}},
    \ I\in\{1,2\}^{k-1}
    \right\}.
\end{align*}
Choose positive integers $\gamma_k$ and $m_k$ sufficiently
large so that
\begin{align}\label{4.5}
    m_k>\gamma_k>m_{k-1}+3,\qquad
    q^{\gamma_k-m_k}<\frac{\delta_{t_k}}{4}
    \quad\text{and}\quad
    q^{-m_k}(C_{k-1}+1)<\frac{\delta_{t_k}}{4}.
\end{align}

The prefix-closed increasing word sequence $\{\mathcal J_n\}$
is constructed simultaneously with $\{\gamma_k\}$ and
$\{m_k\}$ in such a way that
\begin{align*}
    \mathcal J_{m_k}
    =\mathcal J_{\gamma_k}0^{m_k-\gamma_k},
    \qquad
    \mathcal J_{\gamma_k}\subset\Omega^{\gamma_k}.
\end{align*}
In particular, once $\mathcal J_{\gamma_k}$ has been chosen,
we set
\begin{align}\label{12.1}
    \mathcal J_n
    =\mathcal J_{\gamma_k}0^{n-\gamma_k},
    \qquad \gamma_k<n\leq m_k.
\end{align}
For $1\leq j\leq k$, write
 $U_j=u_1\cdots u_{m_j},$ $V_j=u_{m_{j-1}+1}\cdots u_{m_j}$ and $I|_j=i_1\cdots i_j$.
 We adopt the convention that $U_0=I|_0=\emptyset$.
Set
\begin{equation}\label{(6.2)}
    \lambda_k(U,I)
    =\lambda_{k-1}(U_{k-1},I|_{k-1})
    +q^{m_{k-1}}T_{m_k-m_{k-1}}(V_k)
    +q^{m_k}c_k(U,I),
\end{equation}
where  $c_k(U,I)$ is defined as follows.

We set $c_k(U,I)=0$ if $ V_k=0^{m_k-m_{k-1}}$ or $U\in\mathcal J_{m_k}$.
Denote
\begin{align*}
    E_k=\left\{
    U\in\Omega^{m_k}:
    U\notin\mathcal J_{m_k}
    \ \text{and}\
    V_k\neq0^{m_k-m_{k-1}}
    \right\}.
\end{align*}
Since $m_k>\gamma_k$ and
$\mathcal J_{m_k}
=\mathcal J_{\gamma_k}0^{m_k-\gamma_k}$,
it follows that $n_k:=\#E_k\geq1$.
Hence we rewrite $E_k$ as
\begin{align*}
    E_k=\{e_1^{(k)},\ldots,e_{n_k}^{(k)}\}.
\end{align*}
For each $1\leq i\leq n_k$ and
$I\in\{1,2\}^k$, define
\begin{align*}
    c_k(e_i^{(k)},I)
    =\kappa_{t_k}\left(
    q^{m_{k-1}-m_k}T_{m_k-m_{k-1}}(V_k)
    \right)
    +q^{R_k^{(I)}(i)}b_{t_k},
\end{align*}
where $\kappa_{t_k}$ and $b_{t_k}$ are given by
Lemma \ref{thm3.3}, and
$\{R_k^{(I)}(i)\}$ is specified below.

Choose $R_k^{(I)}(1)$ sufficiently large such that
\begin{align*}
\lambda_k(e_1^{(k)},I)\geq q C_{k-1}.
\end{align*}
If $n_k\geq2$, choose
$R_k^{(I)}(2),\ldots,R_k^{(I)}(n_k)$
successively so that
\begin{align*}
    \lambda_k(e_{i+1}^{(k)},I)
    \geq q\lambda_k(e_i^{(k)},I),
    \qquad 1\leq i\leq n_k-1.
\end{align*}
Moreover, we require that
\[
R_k^{(I)}(1)\neq R_k^{(I')}(1),
\qquad \forall\, I,I'\in\{1,2\}^k
\text{ with } I\neq I'.
\]

This completes the inductive construction of
$\lambda_k(U,I)$ for all $U\in\Omega^{m_k}$ and
$I\in\{1,2\}^k$.

\begin{prop}\label{thm6.1}
Let $\{\mathcal{J}_n\}$ be defined by \eqref{12.1}. For any infinite binary encoding $I\in\{1,2\}^{\mathbb{N}}$, write $I|_k=i_1\cdots i_k$ and define
\[
 \Lambda_k(I)=\{\lambda_k(U,I|_k):U\in\Omega^{m_k}\}\quad\mbox{and}\quad
 \Lambda_*(I)=\bigcup_k\Lambda_k(I),
\]
where $\lambda_k(U,I|_k)$ is defined by \eqref{(6.2)}. Then the following conclusions hold.

(i) For $k\geq1$, $\Lambda_k(I)\subset\Lambda_{k+1}(I)$.

(ii) There exists a set $E(I)$, disjoint from $\Lambda(\mathcal J)$, which is a positive $q$-lacunary set and satisfies
\begin{equation*}
 \Lambda_*(I)=\Lambda(\mathcal J)\cup E(I).
\end{equation*}

(iii) For every $t\in\mathcal T$,
\begin{equation}\label{(6.5)}
 \sum_{\lambda\in\Lambda_*(I)}|\hat\nu_t(\xi+\lambda)|^2=W_t(\xi), \quad
\xi\in\R.
\end{equation}
\end{prop}
\begin{proof}
Note that $\Omega^{m_k}0^{m_{k+1}-m_k}\subset\Omega^{m_{k+1}}$. Hence (i) follows from \eqref{(6.2)}.

Define
\[
 E(I)=\bigcup_{k\geq1}\{\lambda_k(U,I|_k):
 U\in E_k\}.
\]
Clearly, $E(I)$ is a positive $q$-lacunary set and $\Lambda(\mathcal{J})\subset\Lambda_*(I)\setminus E(I)$.
Therefore,  to establish (ii), it suffices to show that  $\Lambda_*(I)\setminus E(I)\subset\Lambda(\mathcal{J})$.
For any $\lambda_k(U,I|_k)$ in $\Lambda_*(I)\setminus E(I)$, by \eqref{(6.2)}, we have
\begin{align*}
\lambda_k(U,I|_k)=\lambda_{k-1}(U_{k-1},I|_{k-1})+q^{m_{k-1}}T_{m_k-m_{k-1}}(V_{k}).
\end{align*}
Note that if $U\in \mathcal{J}_{m_k}$, then $\lambda_k(U,I|_k)=T_{m_k}(U)\in \Lambda(\mathcal{J})$.
Hence it remains only to consider $V_{k}=0^{m_k-m_{k-1}}$.
In this case, either there exists $k_0<k-1$ such that $U_{k_0}\in\mathcal{J}_{m_{k_0}}$ and $V_j=0^{m_j-m_{j-1}}$ for $k_0+1\leq j\leq k-1$, or $U_{k-1}=0^{m_{k-1}}$. These give  $\lambda_k(U,I|_k)\in \Lambda(\mathcal{J})$, which implies that $\Lambda_*(I)\setminus E(I)\subset\Lambda(\mathcal{J})$.

Finally, we prove (iii). We claim that there exists
$\epsilon_{t_k}>0$ such that
\begin{align*}
|\hat\nu_{t_k}(q^{-m_k}(\xi+\lambda))|^2
\geq\epsilon_{t_k}W_{t_k}(q^{-m_k}(\xi+\lambda)),
\quad \forall\;|\xi|\leq1,\;\lambda\in\Lambda_k(I).
\end{align*}
The proof of this claim is divided into the following three cases.

\textbf{Case 1:} $\xi\in[0,1]$ and $\lambda\in\Lambda(\mathcal{J})$. By \eqref{4.5} and \eqref{(6.2)}, we have
\begin{align*}
q^{-m_k}|\xi+\lambda|\leq q^{-m_k}+q^{\gamma_k-m_k}<\frac{\delta_{t_k}}{2}.
\end{align*}
The definition of $\delta_{t_k}$ implies $|\hat\nu_{t_k}(q^{-m_k}(\xi+\lambda))|^2\geq1/2$.

\textbf{Case 2:} \(\xi\in[0,1]\) and \(\lambda=\lambda_k(U,I|_k)\) with \(U\notin\mathcal J_{m_k}\) and \(V_k=0^{m_k-m_{k-1}}\).
By \eqref{(6.2)}, we have \(\lambda\in\Lambda_{k-1}(I)\). It follows from \eqref{4.5} that
\[
q^{-m_k}|\xi+\lambda|
\leq q^{-m_k}(1+C_{k-1})
<\frac{\delta_{t_k}}4.
\]
Hence, by the definition of \(\delta_{t_k}\), we obtain
\[
|\widehat{\nu}_{t_k}(q^{-m_k}(\xi+\lambda))|^2
\geq\frac12.
\]

\textbf{Case 3:}  $\xi\in[0,1]$ and \(\lambda=\lambda_k(U,I|_k)\) with \(U=e_i^{(k)}\in E_k\) for some \(1\leq i\leq n_k\). By \eqref{(6.2)}, we have
\[
\begin{aligned}
q^{-m_k}(\xi+\lambda)
=q^{-m_k}\bigl(\xi+\lambda_{k-1}(U_{k-1},I|_{k-1})\bigr)
+q^{m_{k-1}-m_k}T_{m_k-m_{k-1}}(V_k)
+c_k(U,I|_k).
\end{aligned}
\]
Denote
\[
x_k=q^{m_{k-1}-m_k}T_{m_k-m_{k-1}}(V_k)
\]
and
\[
y_k(\xi)=q^{-m_k}\bigl(\xi+\lambda_{k-1}(U_{k-1},I|_{k-1})\bigr).
\]
Then, by the definition of \(c_k(U,I|_k)\), we have
\[
\begin{aligned}
q^{-m_k}(\xi+\lambda)
&=x_k+y_k(\xi)+\kappa_{t_k}(x_k)
+q^{R_k^{(I|_k)}(i)}b_{t_k}.
\end{aligned}
\]
Clearly, \(x_k\in[0,1)\). Moreover, by \eqref{4.5},
\[
|y_k(\xi)|
\leq q^{-m_k}(1+C_{k-1})
<\frac{\delta_{t_k}}4.
\]
Thus, by the choice of \(R_k^{(I|_k)}(i)\) and Lemma \ref{thm3.3}, we obtain
\[
|\widehat\nu_{t_k}(q^{-m_k}(\xi+\lambda))|^2
\geq\theta_{t_k}W_{t_k}(x_k+y_k(\xi)).
\]
Since \(c_k(U,I|_k)\in\mathbb Z\), the periodicity of \(W_{t_k}\) yields
\[
|\widehat\nu_{t_k}(q^{-m_k}(\xi+\lambda))|^2
\geq\theta_{t_k}W_{t_k}(q^{-m_k}(\xi+\lambda)).
\]
Summarizing the above three cases and noting that \(0\leq W_{t_k}\leq1\) on \(\mathbb R\), we conclude that the claim holds with
\[
\epsilon_{t_k}=\min\{1/2,\theta_{t_k}\}.
\]

Combining the claim, \eqref{6.0}, and Proposition \ref{thm4.1}, we obtain \eqref{(6.5)}. The proof is complete.
\end{proof}

With the help of this proposition, we can construct
common spectra for $\mathcal{T}$ (see \eqref{1.7}).

\begin{thm}\label{thm 3.4}
Let $\mu=\mu_{q,\mathcal{D}}$, $F$ and $\{\mathcal{J}_n\}$ be defined by \eqref{2.1}, \eqref{(2.1)} and  \eqref{12.1}, respectively. For any binary encoding $I\in\{1,2\}^{\mathbb{N}}$,
$t\Lambda(I)$ is a spectrum of $\mu$ for all $t\in\mathcal{T}$, where $\Lambda(I)=\Lambda_*(I)+F$ and $\Lambda_*(I)$ is given in Proposition \ref{thm6.1}.
Moreover, the family $\{\Lambda(I):I\in\{1,2\}^{\mathbb N}\}$ has the cardinality of the continuum.
\end{thm}
\begin{proof}
Since $F\subset[0,1)$ and $\Lambda_*(I)\subset\Z$, the sets $\{f\}+\Lambda_*(I)$ for $f\in F$ are pairwise disjoint.
Therefore, for $t\in\mathcal T$ and any $\xi\in\R$, applying \eqref{(6.5)} and \eqref{(2.4)}, we obtain
\[
 \sum_{\omega\in\Lambda(I)}|\widehat\mu(\xi+t\omega)|^2
    =\sum_{f\in F}W(\xi+tf)=1.
\]
This and \cite{JP98} show that $t\Lambda(I)$ is a spectrum of $\mu$.

Finally, it is straightforward to see that  $\{\Lambda(I):I\in\{1,2\}^{\mathbb N}\}$ has the cardinality of the continuum.  The proof is complete.
\end{proof}

\section{Beurling density and dimension}\label{Section4}
In this section, we construct a prefix-closed increasing word sequence $\{\mathcal J_n\}$ such that
for every $0<\sigma<\log \# \mathcal{D}/\log q$ and every $\zeta\in[0,+\infty]$,
\[
 \dim_{\mathrm{Be}}\Lambda(\mathcal J)=\sigma\quad\mbox{and}
                 \quad D_\sigma^+(\Lambda(\mathcal J))=\zeta,
\]
where $D_\sigma^+(\Lambda(\mathcal J))=\zeta$ and $\dim_{\mathrm{Be}} E$ are given in \eqref{1.4} and \eqref{1.5}, respectively.
This construction is a key ingredient in the proof of the second part of Theorem \ref{thm1.1}. Throughout this section, we continue to use the notation introduced at the beginning of Section \ref{Section3} and write $r_0=\log\#\mathcal{D}/\log q$.

\begin{lem}\label{dc1}
Let $\{\mathcal J_n\}$ and $\Lambda(\mathcal{J})$ be given in Definition \ref{de5.1}.
If $q^{n_h}\leq2h<q^{n_h+1}$ for some integer $n_h\in\mathbb N$, then
\begin{equation}\label{(5.1)}
 M_{\Lambda(\mathcal J)}(h)
=M_{T_{n_h+2}(\mathcal J_{n_h+2})}(h),
\end{equation}
where $M_E$ is defined by \eqref{1.4}. Moreover, the supremum on the right-hand side of \eqref{(5.1)} can be attained by a center in $[0,q^{n_h+2})$.
\end{lem}
\begin{proof}
Note that $T_{n_h+2}(\mathcal{J}_{n_h+2})\subset \Lambda(\mathcal{J})$. This gives $ M_{\Lambda(\mathcal J)}(h)
\geq M_{T_{n_h+2}(\mathcal J_{n_h+2})}(h)$. Hence, to prove \eqref{(5.1)}, it  remains to establish the reverse inequality $ M_{\Lambda(\mathcal J)}(h)
\leq M_{T_{n_h+2}(\mathcal J_{n_h+2})}(h)$. Write $B(x,h)=(x-h,x+h)$. For any two different $\lambda,\lambda'\in\Lambda(\mathcal J)\cap B(x,h)$, write
$\lambda=\sum_{r\geq1}w_rq^{r-1}$ and
$\lambda'=\sum_{r\geq1}w'_rq^{r-1}$, where $w_r,w'_r\in\mathcal L$
and both digit sequences are eventually zero.
Thus,
\[
\begin{split}
 |\lambda-\lambda'|\geq q^{j-1}-(q-2)\sum_{r=0}^{j-2}q^r
=\frac{q^{j-1}+q-2}{q-1}>2h
\end{split}
\]
for $j\geq n_h+3$.
This contradicts the fact that the diameter of $B(x,h)$ is $2h$. Hence $w_r=w_r'$ for all $r\geq n_h+3$, and  there exists $v=\sum_{r\geq n_h+3}w_rq^{r-1}$ (depending on $x$) such that for $\lambda\in\Lambda(\mathcal{J})\cap B(x,h)$,
\[
 \lambda-v\in T_{n_h+2}(\mathcal J_{n_h+2}),\qquad
                 \lambda-v\in B(x-v,h).
\]
This implies that
\[
 \#(B(x,h)\cap\Lambda(\mathcal J))
 \leq\#(B(x-v,h)\cap T_{n_h+2}(\mathcal J_{n_h+2}))
 \leq M_{T_{n_h+2}(\mathcal J_{n_h+2})}(h).
\]
Taking the supremum over $x$, we obtain $ M_{\Lambda(\mathcal J)}(h)
\leq M_{T_{n_h+2}(\mathcal J_{n_h+2})}(h)$.

Since $T_{n_h+2}(\mathcal J_{n_h+2})$ is a finite discrete set with at most $d^{n_h+2}$ elements, there exists $x_0$ such that
\begin{align*}
M_{T_{n_h+2}(\mathcal J_{n_h+2})}(h)=\#(B(x_0,h)\cap T_{n_h+2}(\mathcal J_{n_h+2}))\in\{0,1,\cdots,d^{n_h+2}\}.	
\end{align*}
Suppose that $x_0\notin[0,q^{n_h+2})$.  Write $B_1(x,h)=B(x,h)\cap[0,q^{n_h+2})$.  Then there exists $x_1$ in $[0,q^{n_h+2})$ such that $B_1(x_0,h)\subset B_1(x_1,h)$. Consequently,
\begin{align*}
M_{T_{n_h+2}(\mathcal J_{n_h+2})}(h)=\#(B_1(x_0,h)\cap T_{n_h+2}(\mathcal J_{n_h+2}))\leq \#(B(x_1,h)\cap T_{n_h+2}(\mathcal J_{n_h+2})),
\end{align*}
where the last inequality follows from $T_{n_h+2}(\mathcal J_{n_h+2})\subset[0,q^{n_h+2})$ and the monotonicity of $M_E$.
Thus $x_1$ is the desired point, and the proof is complete.
\end{proof}

Write $r_0=\log\#\mathcal{D}/\log q$,

\begin{align}\label{4.2}
 \Gamma_0=\{0\},\qquad\Gamma_n=T_n(\Omega^n),\qquad
 \Gamma=\bigcup_{n\geq1}\Gamma_n.
\end{align}

\begin{re}\label{re4.2}
For $\mathcal J_n=\Omega^n$, Lemma \ref{dc1} gives
$M_\Gamma(h)=M_{\Gamma_{n_h+2}}(h)$.
\end{re}

\begin{lem}\label{dc2}

Let $D_v^+(E)$ be defined by \eqref{1.4}. Write $r_0=\log d/\log q$. Then
\[
1\leq D_{r_0}^+(\Gamma)\leq 2^{r_0}d^2.
\]
\end{lem}
\begin{proof}
For $h\geq1$, take the integer $n_h\geq0$ such that $q^{n_h}\leq2h<q^{n_h+1}$.
Substituting $\mathcal{J}$ for $\Omega^n$,  we obtain $M_\Gamma(h)=M_{\Gamma_{n_h+2}}(h)$.
Since $\#\Omega=d=q^{r_0}$, it follows that
\begin{align}\label{5.2}
 M_\Gamma(h)\leq d^{n_h+2}\leq 2^{r_0}d^2h^{r_0}.
\end{align}

This gives $ D_{r_0}^+(\Gamma)\leq 2^{r_0}d^2$.
Note that $\Gamma_n\subset B(0,q^n)$. Hence
\[
\frac{M_\Gamma(q^n)}{(q^n)^{r_0}}
 \geq\frac{\#\Gamma_n}{q^{nr_0}}=1.
\]
Letting $n\to\infty$, we have $D_{r_0}^+(\Gamma)\geq1$. The proof is complete.
\end{proof}

\begin{lem}\label{dc3}
Let $\beta,\gamma$ be integers with $0\leq\beta<\gamma$, and let
\begin{align*}
F_{\beta,\gamma}(S)=S+q^\beta\Gamma_{\gamma-\beta},\quad S\subset\Gamma_\beta.
\end{align*}
For every interval $U$, write  $s=\#S$. Then
\begin{equation}\label{(5.2)}
 \left|\#(F_{\beta,\gamma}(S)\cap U)-\frac s {d^\beta}\#(\Gamma_\gamma\cap U)\right|\leq2s.
\end{equation}
Moreover,
$$|M_{F_{\beta,\gamma}(S)}(h)-\frac s {d^\beta} M_{\Gamma_\gamma}(h)|\leq2s,\quad h>0,$$
where $M_E$ is defined by \eqref{1.4}.
\end{lem}
\begin{proof}
Write $\Gamma_{\gamma-\beta}=\{v_i\}_{i=1}^{d^{\gamma-\beta}}$ with $0=v_1\leq v_2\leq\cdots\leq v_{d^{\gamma-\beta}}$.  Denote $B_i=(\Gamma_\beta+q^\beta v_i)\cap U$ and $C_i=(S+q^\beta v_i)\cap U$.
Then
\begin{align}\label{5.1}
\#(F_{\beta,\gamma}(S)\cap U)-\frac s {d^\beta}\#(\Gamma_\gamma\cap U)=\sum_{i=1}^{d^{\gamma-\beta}}\left(\# C_i-\frac{s}{d^\beta}\# B_i \right).
\end{align}
It can be seen from $C_i\subset B_i$ that
\begin{align*}
\begin{cases}
\# B_i=\# C_i=0,\quad &B_i=\emptyset,\\
\# B_i=d^\beta \quad \mbox{and}\quad \# C_i=s, &\Gamma_\beta+q^\beta v_i\subset U.
\end{cases}
\end{align*}
In these two cases, we have $\# C_{i}-\frac s {d^\beta}\# B_{i}=0$.
Note that $\Gamma_\beta\subset [0,q^\beta)$. This gives $B_i\cap B_j=\emptyset$ for $i\not=j$.
Thus, if the right-hand side of $\eqref{5.1}$ is non-zero, then there exists a sequence $1\leq i_1\leq i_2\leq \cdots \leq i_k\leq d^{\gamma-\beta}$ such that
\begin{align*}
\Gamma_\beta+q^\beta v_{i_j}\subset U\;(2\leq j\leq k-1)\quad \mbox{and}\quad \Gamma_\beta+q^\beta v_i\not\subset U\;\mbox{for some}\;j\in\{1,k\}.
\end{align*}
Combining this and \eqref{5.1}, we have
\begin{align*}
\left|\#(F_{\beta,\gamma}(S)\cap U)-\frac s {d^\beta}\#(\Gamma_\gamma\cap U)\right|\leq \left|\# C_{i_1}-\frac s {d^\beta}\# B_{i_1}\right|+\left|\# C_{i_k}-\frac s {d^\beta}\# B_{i_k}\right|.
\end{align*}
Note that $0\leq \# C_i\leq s$ and $0\leq \# B_i\leq d^\beta$. Hence the right-hand side in the above inequality is less than $2s$.

For every $x\in\mathbb R$, \eqref{(5.2)} gives
\[
\frac s {d^\beta}\#(\Gamma_\gamma\cap B(x,h))-2s\leq\#(F_{\beta,\gamma}(S)\cap B(x,h))
\leq \frac s {d^\beta} M_{\Gamma_\gamma}(h)+2s.
\]
Taking the supremum over $x$, we obtain
\[
\frac s {d^\beta}M_{\Gamma_\gamma}(h)-2s\leq M_{F_{\beta,\gamma}(S)}(h)\leq \frac s {d^\beta} M_{\Gamma_\gamma}(h)+2s.
\]
This completes the proof.
\end{proof}

For $k\geq1$, a finite subset $E\subset\Gamma_k$ is called \emph{closed under digit
truncation} if every digit truncation of every element of $E$ remains in $E$, that is,
\begin{align*}
\phi_j(x):=x\mod{q^j}\in E,\quad \mbox{whenever } x\in E \; \mbox{and } 1\leq j\leq k.
\end{align*}

\begin{lem}\label{dc4}
Let $0<\sigma<r_0$,  let $k\geq2$ be an integer, and let
$F\subset\Gamma_k$ be a finite set containing zero and closed under digit truncation.
Given $c_1>c_2>0$ and a sufficiently large integer
$\gamma$, there exist integers $A\geq2$, $k+3\leq\alpha<\beta<\gamma$ and a set $S\subset\Gamma_\beta$ with $s=\#S=A\#F$ such that the following conclusions hold.

\begin{enumerate}[(i)]
\item Let $M_E(h)$ be defined as in \eqref{1.4}. Then
\begin{align*}
c_1-\frac12c_2\leq\frac{s}{d^\beta}\sup_{h\geq q^k}\frac{M_{\Gamma_\gamma}(h)}{h^\sigma}\leq c_1.
\end{align*}

\item Let $F_{\beta,\gamma}(S)$ be defined as in
Lemma \ref{dc3}. Then $F_{\beta,\gamma}(S)$ is closed under digit truncation,  $F\subset F_{\beta,\gamma}(S)$, $\phi_\alpha(F_{\beta,\gamma}(S))=F$, $\# F_{\beta,\gamma}(S)/q^{\sigma\gamma}\leq c_1$,
and
\[
 c_1-c_2\leq\sup_{q^k\leq h\leq q^\gamma}\frac{M_{F_{\beta,\gamma}(S)}(h)}{h^\sigma}
                  \leq\max\left\{\frac{\# {F}}{q^{k\sigma}},c_1\right\}+c_2.
 \]
\end{enumerate}
%
%
%
\end{lem}
\begin{proof}
We first prove (i). Since $\Gamma_\gamma\subset B(0,q^\gamma)$ and
$\#\Gamma_\gamma=d^\gamma$,  it follows that
\begin{align*}
z:=\sup_{h\geq q^k}\frac{M_{\Gamma_\gamma}(h)}{h^\sigma}\geq \frac{M_{\Gamma_\gamma}(q^\gamma)}{q^{\sigma\gamma}}
          =q^{(r_0-\sigma)\gamma}.
\end{align*}
For $q^k\leq h\leq q^\gamma$, \eqref{5.2} implies that there exists $C>0$ such that
\[
 \frac{M_{\Gamma_\gamma}(h)}{h^\sigma}
 \leq\frac{M_\Gamma(h)}{h^\sigma}
 \leq Ch^{r_0-\sigma}\leq Cq^{(r_0-\sigma)\gamma}.
\]
Note that $M_{\Gamma_\gamma}(h)/h^\sigma=d^\gamma/h^\sigma$
is decreasing for $h\geq q^\gamma$. Therefore
\begin{align}\label{5.3}
q^{(r_0-\sigma)\gamma}\leq z=\sup_{h\geq q^k}\frac{M_{\Gamma_\gamma}(h)}{h^\sigma}=\sup_{q^k\leq h\leq q^\gamma}\frac{M_{\Gamma_\gamma}(h)}{h^\sigma}\leq  Cq^{(r_0-\sigma)\gamma}.
\end{align}

For $\gamma$, we introduce the auxiliary function
\[
G_\gamma(x)=\frac{(x+1)zN}{d^x},
\]
where $N=\#F$. By \eqref{5.3}, we have
\begin{align*}
N(x+1)q^{(r_0-\sigma)\gamma-r_0x}\leq G_\gamma(x)\leq CN(x+1)q^{(r_0-\sigma)\gamma-r_0x},\quad x>0.
\end{align*}
This gives $G_\gamma(k+2)\to\infty$ and $G_\gamma(\gamma)\to0$ as $\gamma\to\infty$.
Hence, for sufficiently large $\gamma$, there exists $b\in(k+2,\gamma)$ such that
\[
G_\gamma(b)=\frac{(b+1)zN}{d^b}=c_1.
\]
Taking logarithms to base $q$ yields the exact identity
\[
 r_0 b=\log_q z+\log_q(b+1)+\log_q(N/c_1).
\]
Write $a=(r_0-\sigma)/r_0\in(0,1)$.  From \eqref{5.3} again, we obtain
\[
b=a\gamma+O(\log\gamma).
\]
Set
\[
 \beta=\lfloor b\rfloor,\qquad
 \kappa=\frac{c_1 d^\beta}{zN},\qquad A=\lfloor\kappa\rfloor.
\]
Then $\kappa=(b+1)d^{\beta-b}$. Since $b-1<\beta\leq b$, it follows that
\begin{align}\label{5.4}
 \frac{b+1}{d}\leq\kappa\leq b+1,
 \qquad \frac{b+1}{d}-1\leq A\leq b+1.
\end{align}
Obviously, $A\geq2$ for large $\gamma$.
Using $0\leq\kappa-A<1$, we have
\[
\begin{split}
 0\leq c_1-\frac{ANz}{d^\beta}
 &=(\kappa-A)\frac{Nz}{d^\beta}
 <\frac{Nz}{d^\beta}=\frac{c_1 d^{b-\beta}}{b+1}
 \leq\frac{c_1d}{b+1}\longrightarrow0,\quad \gamma\to\infty.
\end{split}
\]
Hence (i) holds.

In the following, we give the proof of (ii). Write $\ell=\lceil\log_{d} A\rceil$ and $\alpha=\beta-\ell$.
Then $d^\ell\geq A$ and $\Gamma_\ell$ contains at least $A$ elements.
Let $Q_A$ consist of the $A$ smallest elements in $\Gamma_\ell$, and define
\[
 S=F+q^\alpha Q_A.
\]
Clearly, $F\subset S$. From the construction of $\beta$, we have
\begin{align}\label{5.5}
 \beta=a\gamma+O(\log\gamma),\qquad
 \ell=\log_{d}\gamma+O(1),\qquad
 \alpha=a\gamma+O(\log\gamma).
\end{align}
Thus $\alpha>k+3$ and $\alpha<\beta<\gamma$.

For any $x\in F_{\beta,\gamma}(S)$, write
\begin{align*}
x=x_1+0+q^\alpha x_2+q^\beta x_3, \quad x_1\in F,\;x_2\in Q_A,\; x_3\in \Gamma_{\gamma-\beta}.
\end{align*}
This gives
\begin{align*}
\phi_j(x)=
\begin{cases}
\phi_j(x_1),\quad &1\leq j\leq k,\\
x_1,&k<j\leq\alpha,\\
x_1+q^\alpha \phi_{j-\alpha}(x_2),&\alpha<j\leq \alpha+\ell,\\
x_1+q^\alpha x_2+q^\beta\phi_{j-\beta}(x_3),& j>\beta.
\end{cases}
\end{align*}
Thus $\phi_\alpha(F_{\beta,\gamma}(S))=F$. Combining the above equality with the fact that $\Gamma_{\gamma-\beta}$ and $F$ are closed under digit truncation, we see that $F_{\beta,\gamma}(S)$ is closed under digit truncation if and only if $Q_A$ is closed under digit truncation.  Since $\phi_j(y)\leq y$ for all $y\in Q_A$ and $j\geq1$, it follows from the definition of $Q_A$ that $\phi_j(y)\in Q_A$. Hence $F_{\beta,\gamma}(S)$ is closed under digit truncation. By \eqref{5.3}, we obtain
\begin{align*}
\frac{\#F_{\beta,\gamma}(S)}{q^{\sigma\gamma}}
 =\frac{sd^{\gamma-\beta}}{q^{\sigma\gamma}}
 =\frac{s}{d^\beta} q^{(r_0-\sigma)\gamma}\leq c_1.
\end{align*}

Set
\[
R=\frac{q^\alpha}{4q},\qquad
R'=\frac{q^\beta}{4q}.
\]
Then $q^{k}<R<R'<q^\gamma$ since $q\geq2$ and $\alpha>k+3$.
From \eqref{5.4} and \eqref{5.5}, we have
\[
 \frac{2s}{R^\sigma}
 \leq2\# F(\gamma+1)(4q)^\sigma q^{-\sigma a\gamma/2}\longrightarrow0, \quad \gamma\to\infty.
\]
Choose $\gamma$ large enough that $s/R^\sigma<c_2/8$. The proof of the last result will be divided into the following two steps.

\smallskip\noindent\textbf{Step 1: Estimating the upper bounds.}
For any $v\in F$, it is easy to see that $|v+2R|<q^\alpha$. This implies
\begin{align*}
\#((v+q^\alpha Q_A+q^\beta\Gamma_{\gamma-\beta})\cap B(x,h))\leq1 \quad \mbox{for } q^k<h<R.
\end{align*}
Thus
\[
\frac{M_{F_{\beta,\gamma}(S)}(h)}{h^\sigma}\leq\frac{\# F}{q^{k\sigma}} \quad \mbox{for } q^k<h<R.
\]
Similarly, if $R\leq h<R'$, we have
\begin{align*}
\#((v+q^\beta\Gamma_{\gamma-\beta})\cap B(x,h))\leq1, \quad \forall \; v\in S,
\end{align*}
and
\[
\frac{M_{F_{\beta,\gamma}(S)}(h)}{h^\sigma}\leq\frac{s}{R^\sigma}<\frac{c_2}{8}.
\]
If $R'\leq h\leq q^\gamma$, Lemma \ref{dc3} and (i) give
\[
\begin{split}
 \frac{M_{F_{\beta,\gamma}(S)}(h)}{h^\sigma}
 &\leq\frac{s}{d^\beta}\frac{M_{\Gamma_\gamma}(h)}{h^\sigma}+\frac{2s}{h^\sigma}\leq c_1+c_2/4.
\end{split}
\]
Summarizing the above analysis, we obtain the desired upper bounds.

\smallskip\noindent\textbf{Step 2: Estimating the lower bound.}
Let $z$ be defined by \eqref{5.3}. We claim that
\begin{align*}
z=\sup_{R\leq h\leq q^\gamma}\frac{M_{\Gamma_\gamma}(h)}{h^\sigma}.
\end{align*}
From \eqref{5.2} and \eqref{5.3}, we have
\[
 \frac{1}{z}\sup_{q^k\leq h<R}\frac{M_{\Gamma_\gamma}(h)}{h^\sigma}
 \leq  C(4q)^{-(r_0-\sigma)}q^{-(r_0-\sigma)(\gamma-\alpha)}
 \longrightarrow0,\quad \gamma\to\infty.
\]
This proves the claim.
Thus, there exists
$h_*\in[R,q^\gamma]$ such that
\[
\frac{s}{d^\beta}\frac{M_{\Gamma_\gamma}(h_*)}{h_*^\sigma}> \frac{s}{d^\beta}z-\frac{c_2}{4}.
\]
Combining this inequality and Lemma \ref{dc3}, we obtain
\[
\begin{split}
 \frac{M_{F_{\beta,\gamma}(S)}(h_*)}{h_*^\sigma}
 &\geq \frac{s}{d^\beta}\frac{M_{\Gamma_\gamma}(h_*)}{h_*^\sigma}
-\frac{2s}{h_*^\sigma}> \frac{s}{d^\beta} z-\frac{c_2}{4}-\frac{c_2}{4}
 \geq c_1-c_2.
 \end{split}
\]
The proof is complete.
\end{proof}


\begin{lem}\label{dc6}
Let $\sigma>0$.  Suppose that there exists $C>0$ such that  $M_\Lambda(h)/h^\sigma\leq C\log h$ for all sufficiently large $h$,
 and that
\[
       \limsup_{h\to\infty}(\log h)\frac{M_\Lambda(h)}{h^\sigma}>0.
\]
Then $\dim_{\mathrm{Be}}\Lambda=\sigma$.
\end{lem}
\begin{proof}
For any $u>\sigma$, we have
\[
 0\leq\frac{M_\Lambda(h)}{h^u}
   =\frac{M_\Lambda(h)}{h^\sigma}h^{\sigma-u}
   \leq C\frac{\log h}{h^{u-\sigma}}\longrightarrow0, \quad h\to\infty.
\]
Thus $D_u^+(\Lambda)=0$ for every $u>\sigma$ and
$\dim_{\mathrm{Be}}\Lambda\leq \sigma$.

The assumption shows that there are
$c>0$ and a sequence $h_j\to\infty$ satisfying
\[
                  \frac{M_\Lambda(h_j)}{h_j^\sigma}\geq\frac{c}{\log h_j}.
\]
For any $0<u<\sigma$, it follows that
\[
 \frac{M_\Lambda(h_j)}{h_j^u}
 =\frac{M_\Lambda(h_j)}{h_j^\sigma}h_j^{\sigma-u}
 \geq\frac{c h_j^{\sigma-u}}{\log h_j}\longrightarrow\infty,\quad j\to\infty.
\]
This implies $D_u^+(\Lambda)=\infty$ for every $0<u<\sigma$
and $\dim_{\mathrm{Be}}\Lambda\geq \sigma$.  The proof is complete.
\end{proof}

\begin{lem}\label{lem 5.8}
For every $0<\sigma<r_0$ and $\zeta\in[0,+\infty]$, there is a prefix-closed
increasing word sequence $\{\mathcal J_n\}$ and a sequence $\{\gamma_k\}$ such that
\begin{equation}\label{(5.3)}
 c_1^{(k)}- c_2^{(k)}\leq
 \sup_{q^{\gamma_{k-1}}\leq h\leq q^{\gamma_k}}
       \frac{M_{\Lambda(\mathcal J)}(h)}{h^\sigma}
                \leq\max\left\{ c_1^{(k-1)}, c_1^{(k)}\right\}+ c_2^{(k)},
\end{equation}
where  $k\geq2$ and
\[
 c_1^{(k)}=\begin{cases}
 \zeta,&0<\zeta<\infty,\\
(\log_{d}(k+1))^{-1},&\zeta=0,\\
 \log_{d}(k+1),&\zeta=\infty,
 \end{cases}
 \qquad  c_2^{(k)}=\frac{\min\{1,c_1^{(k)}\}}{(k+1)^2}.
\]
\end{lem}
\begin{proof}
We first construct the prefix-closed increasing word sequence $\{\mathcal J_n\}$. Choose a sequence $\{\gamma_k\}$ such that
\begin{align*}
\gamma_0\geq2,\quad \gamma_k\geq k^2\quad \mbox{and}\quad \gamma_k\geq (k+1)\gamma_{k-1}.
\end{align*}
Take $F_k\subset\Gamma_{\gamma_k}$ containing zero and closed under digit truncation.
As in the proof of Lemma \ref{dc4} (ii), there exist  $A_k$, $\alpha_k$, $\beta_k$, $\ell_k$ and $Q_{A_k}$ such that
\begin{align*}
S_k=F_{k-1}+q^{\alpha_k}Q_{A_k},\qquad
 F_k=S_k+q^{\beta_k}\Gamma_{\gamma_k-\beta_k}
\end{align*}
and
\begin{align*}
 \beta_k=a\gamma_k+O(\log\gamma_k),\qquad
  \alpha_k=a\gamma_k+O(\log\gamma_k),\qquad
\ell_k=\beta_k-\alpha_k=\log_{d}\gamma_k+O(1),
\end{align*}
where $a=1-\sigma/r_0\in(0,1)$. By Lemma \ref{dc4} (ii), we obtain
\begin{equation}\label{(5.4)}
\frac{\#F_k}{q^{\sigma\gamma_k}}\leq c_1^{(k)}.
\end{equation}
Let $F_0=\{0\}$, and let $\mathcal J_n=\{0^n\}$ for $0\leq n\leq\gamma_0$.
Let $\mathcal Q_k\subset\Omega^{\ell_k}$ be the words corresponding
to $Q_{A_k}$, that is, $Q_{A_k}=T_{\ell_k}(\mathcal Q_k)$. At the endpoint set explicitly
\begin{align*}
 \mathcal J_{\gamma_k}
 =\mathcal J_{\gamma_{k-1}}
       0^{\alpha_k-\gamma_{k-1}}
       \mathcal Q_k\Omega^{\gamma_k-\beta_k}.
\end{align*}
It is easy to see that $F_k=T_{\gamma_k}(\mathcal J_{\gamma_k})$.
For $\gamma_{k-1}\leq n\leq\gamma_k$, define $\mathcal J_n$ as the
set of first $n$ digits of words in $\mathcal J_{\gamma_k}$.
It is easy to check that $\{\mathcal J_n\}$  is a prefix-closed
increasing word sequence, $F_{k-1}\subset F_k$ and
$\Lambda(\mathcal J)=\bigcup_k F_k$.

It remains to prove \eqref{(5.3)}. Note that $\mathcal{J}_{\gamma_{k}+2}=\mathcal{J}_{\gamma_{k}}0^2$ and
\begin{align*}
2h<2q^{\gamma_{k}}\leq q^{\gamma_{k}+1},\quad 0<h\leq q^{\gamma_{k}}.
\end{align*}
Hence by Lemma \ref{dc1}, we have
\begin{align*}
M_{\Lambda(\mathcal J)}(h)=M_{F_k}(h), \quad0<h\leq q^{\gamma_{k}}.
\end{align*}
This and Lemma \ref{dc4} (ii) give
\[
 c_1^{(k)}-c_2^{(k)}\leq
 \sup_{q^{\gamma_{k-1}}\leq h\leq q^{\gamma_k}}
           \frac{M_{\Lambda(\mathcal J)}(h)}{h^\sigma}
 \leq\max\left\{\frac{\#F_{k-1}}{q^{\sigma\gamma_{k-1}}},c_1^{(k)}\right\}+c_2^{(k)}.
\]
Replacing $k$ in \eqref{(5.4)} by $k-1$
and substituting it into the right-hand side of the above inequality yields
\eqref{(5.3)}.  The proof is complete.
\end{proof}

To conclude this section, we state the main result.

\begin{thm}\label{dc7}
For every $0<\sigma<r_0$ and $\zeta\in[0,+\infty]$, there exists $\Lambda(\mathcal J)$ such that
\[
 \dim_{\mathrm{Be}}\Lambda(\mathcal J)=\sigma\quad \mbox{and}\quad D_\sigma^+(\Lambda(\mathcal J))=\zeta.
\]
\end{thm}
\begin{proof}
Let $\Lambda(\mathcal{J})$ be given in Lemma \ref{lem 5.8}. We first consider the upper $\sigma$-Beurling density of $\Lambda(\mathcal{J})$ in the following three cases.

\textbf{Case 1:} $0<\zeta<\infty$. Then $c_1^{(k)}=\zeta$ and $c_2^{(k)}\to0$ as $k$ tends to $\infty$. It follows from \eqref{(5.3)} that $D_\sigma^+(\Lambda(\mathcal J))=\zeta$. This implies $\dim_{\mathrm{Be}}\Lambda(\mathcal J)=\sigma$.

\textbf{Case 2:} $\zeta=0$. In this case, we have $c_1^{(k)}\to0$ and $c_2^{(k)}\to 0$ as $k\to\infty$.
By \eqref{(5.3)} again, we have  $D_\sigma^+(\Lambda(\mathcal J))=0$.

\textbf{Case 3:} $\zeta=\infty$. Then  $c_1^{(k)}\to\infty$ and $c_2^{(k)}\to 0$ as $k\to\infty$.
These and \eqref{(5.3)} give  $D_\sigma^+(\Lambda(\mathcal J))=\infty$.

Finally, we will verify the Beurling dimension of $\Lambda(\mathcal{J})$ by using Lemma \ref{dc6}.
It can be seen from \textbf{Case 1} that $\dim_{\mathrm{Be}}\Lambda(\mathcal J)=\sigma$ when $0<\zeta<\infty$.
Suppose that $\zeta=0$ or $\zeta=\infty$.  For sufficiently large $k$, it follows from \eqref{(5.3)} that
\[
\frac{1}{2\log_d(k+1)}-\frac1{k+1}
\leq\sup_{q^{\gamma_{k-1}}\leq h\leq q^{\gamma_k}}
\frac{M_{\Lambda(\mathcal J)}(h)}{h^\sigma}
\leq2\log_d(k+1)+1.
\]
Note that $\log h\geq \gamma_{k-1}\log d\geq (k-1)^2\log d\geq2\log_{d}(k+1)+1$ for sufficiently large \(k\) and every \(h\in[q^{\gamma_{k-1}},q^{\gamma_k}]\). Hence there exist $C_1,C_2>0$ such that
\begin{align*}
\limsup_{h\to\infty}(\log h)\frac{M_{\Lambda(\mathcal J)}(h)}{h^\sigma}
 \geq C_1\quad\mbox{and}\quad \frac{M_{\Lambda(\mathcal J)}(h)}{h^\sigma}\leq C_2\log h \;\mbox{as }h\to\infty.
\end{align*}
These two inequalities and Lemma \ref{dc6} imply $\dim_{\mathrm{Be}}\Lambda(\mathcal J)=\sigma$. The proof is complete.
\end{proof}

\section{Proofs of Theorem \ref{thm1.1} and Corollary \ref{cor1.3}}\label{Section5}
In this section, we establish a tool for computing the upper $v$-Beurling density of  $ \Lambda_*(I)$ appearing in Proposition \ref{thm6.1}, and complete the proofs of Theorem \ref{thm1.1} and Corollary \ref{cor1.3}.
\begin{lem}\label{thm6.2}
Let $M_E$ and $D_v^+$ be defined by \eqref{1.4}.  Assume that $q>1$ and $E=\{e_n\}$ is a positive $q$-lacunary set, that is, $e_{n+1}\geq qe_n$ for all $n\geq1$. Then
$M_E(h)=O(\log h)$ as $h\to\infty$, and
$D_v^+(C\cup E)=D_v^+(C)$ for all $v>0$ and $C\subset\mathbb{R}$.
\end{lem}
\begin{proof}
For any $x$ and sufficiently large $h$, without loss of generality, we may assume that
\begin{align*}
E\cap B(x,h)=\{e_1,\cdots,e_n\}.
\end{align*}
Obviously, $M_E(h)=O(\log h)$ when $n=1$.
Thus we will focus on the case of $n\geq2$.
Since $E$ is a positive $q$-lacunary set, it follows that
$$2h\geq e_n-e_{n-1}\geq (q-1)e_{n-1}\geq\cdots\geq(q-1)q^{n-2}e_1.$$
This gives $M_E(h)=O(\log h)$ and $D_v^+(E)=0$. Hence
\begin{align*}
D_v^+(C)\leq D_v^+(C\cup E)\leq D_v^+(C)+D_v^+(E)=D_v^+(C),\quad v>0.
\end{align*}
The proof is complete.
\end{proof}

We now proceed to prove Theorem \ref{thm1.1}.
\begin{proof}[Proof of Theorem \ref{thm1.1}]
By Proposition \ref{thm6.1} and Theorem \ref{thm 3.4},
for every binary encoding $I\in\{1,2\}^{\mathbb{N}}$
and every prefix-closed increasing word sequence
$\{\mathcal{J}_n\}$ satisfying \eqref{12.1},
there exists a common spectrum $\Lambda(I)$ for
$\mathcal{T}$ of the form
\begin{align*}
\Lambda(I)=\Lambda_*(I)+F
\quad\mbox{and}\quad
\Lambda_*(I)=\Lambda(\mathcal J)\cup E(I).
\end{align*}
Write $p=\# F$. We first prove that
\begin{align}\label{7.1}
D_v^+(\Lambda(I))=pD_v^+(\Lambda_*(I))=pD_v^+(\Lambda(\mathcal{J})),\quad v>0.
\end{align}

Proposition \ref{thm6.1} (ii) implies $E(I)$ is a positive $q$-lacunary set. Hence the second equality in \eqref{7.1} follows from Lemma \ref{thm6.2}.
Set $R=\max_{f\in F}|f|$.
For any $\lambda\in\Lambda(I)\cap B(x,h)$, write $\lambda=f_1+\lambda_1$ for some $f_1\in F$ and $\lambda_1\in\Lambda_*(I)$. Then $|\lambda_1-x|\leq |f_1|+|\lambda-x|\leq R+h$. This gives
\begin{align*}
\sum_{f\in F}\#((\{f\}+\Lambda_*(I))\cap B(x,h))\leq p\# (\Lambda_*(I)\cap B(x,R+h)),\quad h>0,
\end{align*}
where $B(x,h)=(x-h,x+h)$. Similarly, if $h>R$ and $\lambda_1\in\Lambda_*(I)\cap B(x,h-R)$, then $\lambda_1+f\in\Lambda(I)$ for all $f\in F$. Thus,
\begin{align*}
\sum_{f\in F}\#((\{f\}+\Lambda_*(I))\cap B(x,h))\geq p\# (\Lambda_*(I)\cap B(x,h-R)).
\end{align*}
Note that $\# (\Lambda(I)\cap B(x,h))=\sum_{f\in F}\#((\{f\}+\Lambda_*(I))\cap B(x,h))$. Combining the above two inequalities and \eqref{1.4}, we obtain
\[
 pM_{\Lambda_*(I)}(h-R)\leq M_{\Lambda(I)}(h)\leq pM_{\Lambda_*(I)}(h+R),\quad h>R.
\]
Taking the limsup after division by $h^v$ gives
$D_v^+(\Lambda(I))=pD_v^+(\Lambda_*(I))$ for every $v>0$,
including values zero and infinity. Hence \eqref{7.1} holds.

Write $r_0=\log\# D/\log N$. Then $\log\# \mathcal{D}/\log q=r_0$. In the following, we will complete the proof by considering the following three cases.

\textbf{Case 1:} $0<\sigma<r_0$. For any $\zeta\in[0,+\infty]$,
we inductively choose $\alpha_k$, $\gamma_k$ and
$\mathcal J_{\gamma_k}$ as in the proof of Lemma
\ref{lem 5.8} with $\zeta$ replaced by $\zeta/p$
such that $\alpha_k\geq m_{k-1}+3$, and then choose
$m_k$ such that \eqref{4.5} holds.
Combining Theorem \ref{dc7} and \eqref{7.1}, we obtain
\begin{align*}
 D_\sigma^+(\Lambda(I))=pD_\sigma^+(\Lambda(\mathcal J))=\zeta\quad \mbox{and}\quad \dim_{\mathrm{Be}}\Lambda(I)=\sigma.
\end{align*}

\textbf{Case 2:} $\sigma=0$. Choose $\mathcal{J}_n=\{0^n\}$. Then  $\Lambda(\mathcal{J})=\{0\}$ and $D_v^+(\Lambda(\mathcal{J}))=0$.   Hence by \eqref{7.1}, $D_v^+(\Lambda(I))=0$ for all $v>0$.
This gives $\dim_{\Be}\Lambda(I)=0$.

\textbf{Case 3:} $\sigma=r_0$.
Take the sequences $\{m_{k}\}$, $\{\gamma_{k}\}$ and $\{\alpha_k\}$ such that
\begin{align*}
 m_0=0,\quad \alpha_k>m_{k-1}+3\quad \mbox{and}\quad m_{k}>\gamma_{k}\geq(k+1)\alpha_k,\quad k\geq1.
\end{align*}
Choose  a prefix-closed increasing word sequence  $\{\mathcal{J}_n\}$ for which
\begin{align*}
\mathcal{J}_{m_k}
=\mathcal{J}_{m_{k-1}}
0^{\alpha_k-m_{k-1}}
\Omega^{\gamma_k-\alpha_k}
0^{m_k-\gamma_k},\quad k\geq1.
\end{align*}
Let $\Gamma_k$ and $\Gamma$ be given in \eqref{4.2}. It is easy to see that
\[
 M_{\Lambda(\mathcal J)}(q^{\gamma_k})\geq\#\Gamma_{\gamma_k-\alpha_k}=d^{\gamma_k-\alpha_k}.
\]
Since $\alpha_k/\gamma_k\to0$ as $k\to\infty$, it follows that $D_v^+(\Lambda(\mathcal J))=\infty$ for $0<v<r_0$, and hence $\dim_{\Be}\Lambda(\mathcal{J})\geq r_0$. On the other hand, $\Lambda(\mathcal{J})\subset\Gamma$ and $\dim_{\Be}\Gamma=r_0$ give $\dim_{\Be}\Lambda(\mathcal{J})\leq r_0$. Therefore by \eqref{7.1}, $\dim_{\Be}\Lambda(I)=\dim_{\Be}\Lambda(\mathcal{J})=r_0$.

Combining the above three cases with Theorem \ref{thm 3.4}, we have completed the proof.
\end{proof}

Finally, we give the proof of Corollary \ref{cor1.3}.

\begin{proof}[Proof of Corollary \ref{cor1.3}]
As in Section~6 of \cite{AL23}, by inserting $\{0\}$
where necessary and relabeling the number of stages
as $k$, we may assume that $\ell_1=\cdots=\ell_k=1$.
Let
\begin{equation*}
\mathbf{D}=D+ND+N^2D+\cdots+N^{k-1}D.
\end{equation*}
From the proof of Theorem 6.2 in \cite{AL23}, there exist $\mathbf{D}^{(k-1)}$, $\{\mathbf{B}_{d}\}_{d\in \mathbf{D}^{(k-1)}}$, $\mathbf{L}_{1}$ and $\mathbf{L}_{2}$ such that
\[
\mathbf{D}=\bigcup_{\mathbf{d}\in\mathbf{D}^{(k-1)}}\bigl(\mathbf{d}+N^k\mathbf{{B}_{d}}\bigr),
\]
and the triples
\[
(N^k,\mathbf{D}^{(k-1)},t\mathbf{L}_{1}),\quad (N^k,\mathbf{{B}_{d}},t\mathbf{L}_{2}),\quad (N^k,\mathbf{D}^{(k-1)}\oplus \mathbf{{B}_{d}},t(\mathbf{L}_{1}\oplus\mathbf{L}_{2}))
\]
are Hadamard triples for all $\mathbf{d}\in\mathbf{D}^{(k-1)}$  and $t\in\mathcal T_*$.
Since $\mu_{N,D}=\mu_{N^k,\mathbf{D}}$ and
$\#\mathbf{D}=(\#D)^k<N^k$, the desired result
follows from Theorem \ref{thm1.1}.
\end{proof}

\begin{rem}
The strict inequality $\#D<N$ is essential here. In the proof of
Lemma~\ref{thm3.1}, it supplies a translated alphabet avoiding a given
residue. When $D=\{0,\ldots,N-1\}$, the measure is Lebesgue measure
on $[0,1]$ and its spectra all have Beurling dimension one.
Also, the hypotheses on $\mathcal T$ must include the joint pairings;
preserving only the individual factors is not the hypothesis proved here.
\end{rem}

\section*{Acknowledgement}
The authors are grateful to Dr. Zheng-Yi Lu of the School of mathematics, Hunan University,  for many valuable suggestions that helped improve the paper.

The research of the second author was supported by the
China Postdoctoral Science Foundation - Hunan Joint Support
Program under Grant Number 2026T014HN.
\color{black}

\end{document}